\documentclass[11pt,reqno]{amsart}
\usepackage[a4paper,hmargin=25mm,vmargin=20mm]{geometry}
\usepackage[T1]{fontenc}
\usepackage{lmodern,amsmath,amssymb,mathtools,microtype}
\usepackage{xcolor}
\usepackage[colorlinks=true,linkcolor=blue!50!black,citecolor=blue!50!black,urlcolor=blue!50!black]{hyperref}
\newcommand{\R}{\mathbb R}
\numberwithin{equation}{section}
\newtheorem{theorem}{Theorem}[section]
\newtheorem{lemma}[theorem]{Lemma}
\newtheorem{proposition}[theorem]{Proposition}
\newtheorem{remark}[theorem]{Remark}
\title[The subcritical fractional $p$-Laplace equation]{A Liouville theorem for the subcritical Lane--Emden equation with the fractional $p$-Laplacian}
\date{}
\author[Wang]{Zixuan Wang}
\address{School of Mathematical Sciences\\
Shanghai Jiao Tong University\\
Shanghai, 200240, China} \email{math\_wzx@sjtu.edu.cn}
\author[Xie]{Jiongduo Xie}
\address{School of Mathematical Sciences\\
Shanghai Jiao Tong University\\
Shanghai, 200240, China}
\email{jiongduoxie@outlook.com
}
\hypersetup{pdftitle={Liouville theorems and interior estimates for the fractional p-Laplace equation}}
\begin{document}

\begin{abstract}
We prove that every nonnegative weak solution of the Lane--Emden equation
$(-\Delta)^s_p u=u^q$ in $\mathbb{R}^n$ vanishes for $0<q<p_s^*-1$,
where $0<s<1$, $1<p<\infty$, and
$p_s^*=np/(n-sp)$ if $sp<n$, with $p_s^*=\infty$ otherwise.
No global boundedness, pointwise decay at infinity, or finite-energy assumption is required. When $sp<n$, the upper endpoint is sharp, since the equation with critical exponent $q=p_s^*-1$
admits positive finite-energy solutions. 
We use the minimality of the potential generated by
the truncated source to bound the local integral of $u^{q+1}$
by the energies of the potential and a cutoff of $u$.
To estimate the former, we combine directional stretching and
continuous Steiner symmetrization of both the source and its
potential. After averaging the resulting energy inequality over directions
and radii, we derive the following estimate by iteration and scaling:
\[
 \int_{B_R}u^{q+1}\,dx
 \le C R^{\,n-sp(q+1)/(q-p+1)}
 \qquad\text{for } p-1<q<p_s^*-1.
\]
Since the exponent of $R$ is negative, letting $R\to\infty$ yields $u=0$.
Moreover, the above estimate also provides a sharp interior pointwise bound and controls both the local energy and the tail. 
\end{abstract}

\maketitle
\section{Introduction and main results}\label{sec:intro}

Let $n\ge1$, $0<s<1$, $1<p<\infty$ and $q>0$. We study nonnegative
weak solutions of the fractional Lane--Emden equation
\begin{equation}\label{eq:main}
 L_{s,p}u=u^q \quad\text{in }\R^n,
\end{equation}
where $L_{s,p}=(-\Delta)^s_p$ is the fractional $p$-Laplacian, whose
pointwise expression is given by the Cauchy principal value 
\begin{equation}\label{eq:operator}
 L_{s,p}u(x)
 =2\lim_{\varepsilon\downarrow0}
   \int_{|x-y|>\varepsilon}
   \frac{J_p(u(x)-u(y))}{|x-y|^{n+sp}}\,dy,
\end{equation}
with $ J_p(t)=|t|^{p-2}t$ and $J_p(0)=0 .$
We will use the weak formulation given in Section~\ref{sec:weak}.

The fractional $p$-Laplacian arises as a continuum limit of random conductance models with long-range jumps~\cite{FH2020} and governs nonlinear nonlocal diffusion via
$\partial_t v+L_{s,p}v=0$~\cite{MRT2016,Vaz2020,Vaz2021}. Its energy functional encodes long-range interactions in phase separation models~\cite{GP2006,DFGV2025}. A finite-range variant of the operator describes the elastic forces between the points of the material~\cite{CDMV2019}, while a density-weighted variant captures the alignment of the velocity in collective motion~\cite{Tad2023}. The elliptic theory encompasses the Harnack inequalities,
interior H\"older, and Lipschitz estimates for solutions~\cite{DKP2014,DKP2016,BLS2018,GL2024,BT2025},
H\"older estimates and sharp integrability estimates for their gradients~\cite{GJS2025,GJ2026,BDLM2026},
and nonlinear potential and Calder\'on--Zygmund estimates~\cite{KMS2015,DN2025,SS2026}.
Other studies establish symmetry via the method of moving planes~\cite{CL2018,XY2026} and address the equivalence of solution concepts for homogeneous equations~\cite{KKL2019} as well as for certain inhomogeneous problems~\cite{BM2021}.

Our goal is to prove a Liouville theorem for \eqref{eq:main} throughout
the Sobolev subcritical range. When $sp<n$, two exponents enter the
problem:
\[
 q_S=\frac{n(p-1)}{n-sp},
 \qquad
 q_C=p_s^*-1=\frac{np}{n-sp}-1.
\]
Here $q_S$ is the Serrin exponent and $q_C$ is the Sobolev critical
exponent for \eqref{eq:main}. When $sp\ge n$, we set
$q_S=q_C=p_s^*=\infty$.

For the classical Lane--Emden equation $-\Delta u=u^q$ in $\R^n$,
Gidas and Spruck~\cite{GS1981} and Chen and Li~\cite{CL1991} proved that every
nonnegative $C^2$ solution vanishes if $n>2$ and
$1\le q<(n+2)/(n-2)$. For the local $p$-Laplacian, Serrin and
Zou~\cite{SZ2002} obtained the corresponding
result for $1<p<n$ and $0<q<np/(n-p)-1$.
For the fractional Laplacian ($p=2$, $n>2s$), Chen, Li and
Li~\cite{CLL2017} proved the Liouville theorem for nonnegative
classical solutions when $1<q<q_C$ by the direct method of moving
planes. The results of Chen, Li and Zhang~\cite{CLZ2017} and
Dai and Qin~\cite{DQ2023} cover the full range $0<q<q_C$.

Liu~\cite[Theorem~1.2]{Liu2025} established the nonexistence of
nontrivial nonnegative weak supersolutions of
$L_{s,p}u\ge u^q$ in $\R^n$ for $0<q\le q_S$ and constructed
positive supersolutions for $sp<n$ and $q>q_S$.
See also Del Pezzo and Quaas~\cite{DPQ2026} for viscosity
supersolutions and Del Pezzo, Pichucho and Quaas~\cite{DPPQ2026}
for sums of fractional $p$-Laplacians.
For \eqref{eq:main}, Anthal and
Garain~\cite[Proposition~4.1(ii)]{AG2025} used a global Pohozaev
identity to obtain subcritical nonexistence for $1<p<n$ under
additional regularity and integrability assumptions, including
$u\in W^{s,p}(\R^n)\cap L^\infty(\R^n)\cap L^{q+1}(\R^n)$.
For $q>p-1$, Chen and Li~\cite{CL2018} and Xu and
Yang~\cite[Theorem~1.4]{XY2026} established radial symmetry
and monotonicity of solutions to \eqref{eq:main} under suitable
decay assumptions at infinity. The former treated positive
classical solutions for $p>2$, while the latter considered
nontrivial nonnegative continuous weak solutions for $n\ge2$
and $1<p\le2$.

For $sp<n$ and $p\ne2$, Liu~\cite[Remark~1.3(ii)]{Liu2025}
conjectured that every nonnegative entire weak solution of
\eqref{eq:main} vanishes in the remaining range $q_S<q<q_C.$
Our first theorem confirms this conjecture without assuming global
boundedness, finite energy, or pointwise decay at infinity.

\begin{theorem}\label{th:main}
Let $0<q<p_s^*-1$. Every nonnegative entire weak solution of \eqref{eq:main} is zero almost everywhere.
\end{theorem}

\begin{remark}
For $sp<n$, the endpoint in Theorem~\ref{th:main} is sharp. Let $S$ be the best fractional Sobolev constant. By \cite[Proposition~3.1 and Theorem~1.1]{Brasco}, there is a positive minimizer $W$ with $\|W\|_{p_s^*}=1$ and $L_{s,p}W=S W^{p_s^*-1}$. Hence $S^{1/(p_s^*-p)}W$ is a positive weak solution of \eqref{eq:main} at $q=q_C$.
\end{remark}

For $q>p-1$, the integral estimate \eqref{eq:puremass} used in the proof of Theorem~\ref{th:main} also yields the following interior bounds. We write $B_r=B_r(0)$ and use the seminorm defined in \eqref{eq:seminorm}.

\begin{theorem}\label{th:local}
Let $p-1<q<p_s^*-1$ and let $u$ be a weak solution of $L_{s,p}u=u^q$ in an open set $\Omega\subsetneq\R^n$ with $u\ge0$ a.e. in $\R^n$.\footnote{By Lemma~\ref{fw:regularity}, $u$ has a locally H\"older continuous representative in $\Omega$.} Then, for $x\in\Omega$,
\begin{equation}\label{local:point}
 u(x)\le C\operatorname{dist}(x,\partial\Omega)^{-\beta},
 \qquad \beta=\frac{sp}{q-p+1}.
\end{equation}
In addition, if $B_{2r}(x_0)\subset\Omega$, then
\begin{equation}\label{local:ball}
 \sup_{B_r(x_0)}u+r^{s-n/p}[u]_{W^{s,p}(B_r(x_0))}
 +\left(r^{sp}\int_{|y-x_0|>r}\frac{u(y)^{p-1}}{|y-x_0|^{n+sp}}\,dy\right)^{1/(p-1)}
 \le C r^{-\beta}.
\end{equation}
Here $C>0$ is a constant that depends only on $n,s,p,q$. For $n\le sp$ this includes all finite $q>p-1$.
\end{theorem}

Note that the exponent $\beta$ makes the equation invariant under the rescaling
\begin{equation}\label{eq:scaling}
 v(y)=r^\beta u(x_0+ry),\qquad
 L_{s,p}v(y)=r^{sp+\beta(p-1)}u(x_0+ry)^q=v(y)^q .
\end{equation}

In the range $n>sp$ and $q_S<q<q_C$, compare Liu's estimate for entire supersolutions \cite[(3.26)]{Liu2025} with the estimate for solutions in Proposition~\ref{prop:integral}. With $\beta$ as in \eqref{local:point}, the two bounds read
\begin{align*}
 \int_{B_R}u^q\,dx
 &\le C R^{n-\beta q},&
 n-\beta q&=\frac{(n-sp)(q-q_S)}{q-p+1}>0,\\
 \int_{B_R}u^{q+1}\,dx
 &\le C R^{n-\beta(q+1)},&
 n-\beta(q+1)&=\frac{(n-sp)(q-q_C)}{q-p+1}<0.
\end{align*}
The exponent of $R$ in the first estimate is positive, whereas
that in the second is negative. Letting $R\to\infty$ in the
second estimate therefore gives $u\equiv0$. To derive \eqref{local:point}, write $L_{s,p}u=Vu^{p-1}$ with
$V=u^{q-p+1}$. Since $q_S<q<q_C$,
\[
 \frac{q}{q-p+1}<\frac{n}{sp}<\frac{q+1}{q-p+1}.
\]
Thus, the $L^{q+1}$ estimate, unlike the $L^q$ estimate, controls
$V$ in $L^h$ for some $h>n/(sp)$, which allows us to apply Harnack's
inequality after rescaling.

For $-\Delta u=u^q$ and $-\Delta_p u=u^q$, Pol\'a\v{c}ik,
Quittner and Souplet~\cite[Theorems~2.3 and~3.3]{PQS}
obtained universal bounds for both $u$ and $|\nabla u|$
in terms of the distance to the boundary.
For $(-\Delta)^s u=u^q$, Xu and Cheng~\cite[Theorem~1.5]{XuCheng}
established \eqref{local:point} for nonnegative classical solutions
in arbitrary domains in $\R^n$ with $n\ge3$.
Chen, Li, Wu and Xin~\cite[Theorem~1.8]{CLWX}
obtained the same estimate for $n>2s$ and also considered
more general nonlinearities.
For nonnegative weak solutions of the fractional $p$-Laplace
equation, \eqref{local:ball} gives the corresponding pointwise
bound and also controls the local fractional Sobolev seminorm
and the nonlocal tail.

We now outline the proof of the integral estimate \eqref{eq:puremass}
in the case $sp<n$. In their proof of the subcritical H\'enon--Lane--Emden
conjecture, OpenAI~\cite{OpenAI} sliced the superlevel
sets of the two sources along parallel lines and established an
integral inequality for the Newtonian kernel on pairs of intervals.
Mei and Wei~\cite[Sections~4--5]{MeiWei} adapted this argument to
Riesz potentials for the fractional Lane--Emden system, and
Li, Lu and Zhang~\cite[Section~3.3]{LiLuZhang} extended it to
the weighted case. For the local $p$-Laplacian,
Lu and Zhang~\cite{LZ2026}
employed continuous Steiner symmetrization to control the boundary terms
in a localized Pohozaev identity. 

The key to \eqref{eq:puremass} for $sp<n$ lies in the
variational characterization of the potential generated by
the truncated source. Write
\[
 F(R)=\int_{B_R}u^{q+1}\,dx,\qquad
 g_R=u^q\mathbf1_{B_R},\qquad
 E(v)=[v]_{W^{s,p}(\R^n)}^p,
\]
and let $z_R$ be the finite-energy solution of
$L_{s,p}z_R=g_R$ in $\R^n$.
Taking $\psi u$ as a competitor, with a suitable cutoff $\psi$
equal to one on $B_R$ and supported in $B_t$, we obtain from
the minimality of $z_R$ and the cutoff estimate
\[
 pF(R)\le(p-1)E(z_R)+E(\psi u)
 \le(p-1)E(z_R)+(1+\varepsilon)F(t)
 +C_\varepsilon(t-R)^{-k},
\]
with $k>0$.
The key is to obtain an upper bound for $E(z_R)$ in which
the coefficient of $F(R)$ is strictly less than one.

Our main idea is to stretch both $g_R$ and $z_R$ by a factor
$a=\mathrm{e}^\tau$ in a fixed direction $e$ and then apply continuous
Steiner symmetrization at time $\tau$ in the same direction.
This combined deformation expands a single interval about its
midpoint. Consequently, the transformed source $G_{\tau,e}$
satisfies
\[
 G_{\tau,e}\ge g_R,\qquad
 \int_{\R^n}(G_{\tau,e}-g_R)\,dx
 =(a-1)\int_{\R^n}g_R\,dx.
\]
Using the transformed potential as a competitor, we derive
the directional estimate (see \eqref{dir:average})
\[
 E(z_R)-\frac1p\left.\frac{d}{da}E(Z_a)\right|_{a=1}
 \le \liminf_{a\downarrow1}
 \frac{1}{a-1}\int_{\R^n}(G_{\tau,e}-g_R)z_R\,dx,
\]
where $Z_a$ denotes the stretched potential before symmetrization.
Averaging over directions gives $(1-1/p_s^*)E(z_R)$ on the
left. Since the comparison principle gives $z_R\le u+C$,
with $G_{\tau,e}\ge g_R$, we may replace $z_R$ by $u+C$
on the right-hand side.  Inside $B_R$, since $g_R^{1/q}=u\mathbf1_{B_R}$, convexity and
equimeasurability give
\[
 \int_{B_R}(G_{\tau,e}-g_R)u\,dx
 \le\frac{q}{q+1}\int_{\R^n}
 \bigl(G_{\tau,e}^{1+1/q}-g_R^{1+1/q}\bigr)\,dx
 =(a-1)\frac{q}{q+1}F(R).
\]
Thus the coefficient of $F(R)$ in the upper bound for
$E(z_R)$ is strictly less than one precisely in the
subcritical range, since
\[
 \frac{q}{q+1}<1-\frac1{p_s^*}
 \quad\Longleftrightarrow\quad q<p_s^*-1.
\]
The remaining contribution comes from the mass added outside
$B_R$. Averaging over radii and directions bounds the exterior term by
\[
 \frac{C}{t-\rho}\iint_{B_t\times B_t}
 \frac{u(x)u(y)^q}{|x-y|^{n-1}}\,dx\,dy
 \le\varepsilon F(t)+C_\varepsilon(t-\rho)^{-k}.
\]
For $\varepsilon$ sufficiently small, we conclude that
\[
 F(\rho)\le \sigma  F(t)+C(t-\rho)^{-k},
 \qquad 1\le\rho<t\le 5/4,
\]
with $\sigma\in(0,1)$. Iteration and scaling give \eqref{eq:puremass} without invoking
a Pohozaev identity or an explicit integral representation
of the solution.

The paper is organized as follows. 
In Section~\ref{sec:pre}, we estimate $\int_{B_R}u^q\,dx$
and $E(\psi u)$ and construct the auxiliary potential $z_R$. Section~\ref{sec:integral} combines directional
stretching and continuous Steiner symmetrization with the
minimality of $z_R$ to establish \eqref{eq:puremass}.
These estimates enable us to prove the Liouville theorem
and the interior estimates in Section~\ref{sec:local}.

\section{Preliminaries}\label{sec:pre}
In this section, we lay out Harnack's inequalities for the fractional $p$-Laplacian equations. Then we present a uniform estimate of $L^q$ mass on balls, resulting in a uniform estimate of a local $W^{s,p}$ energy. 

For an open set $\Omega\subset\R^n$, the fractional Sobolev space
$W^{s,p}(\Omega)$ is defined by
\[
 W^{s,p}(\Omega)
 :=\left\{v\in L^p(\Omega):[v]_{W^{s,p}(\Omega)}<\infty\right\},
\]
where
\begin{equation}\label{eq:seminorm}
 [v]_{W^{s,p}(\Omega)}^p
 :=\iint_{\Omega\times\Omega}
 \frac{|v(x)-v(y)|^p}{|x-y|^{n+sp}}\,dx\,dy.
\end{equation}
We write $v\in W^{s,p}_{\rm loc}(\Omega)$ if
$v\in W^{s,p}(D)$ for every open set $D\Subset\Omega$.
For simplicity, we set
\[
 [v]_{s,p}=[v]_{W^{s,p}(\R^n)},\qquad E(v)=[v]_{s,p}^p.
\]
Unless otherwise specified, double integrals are taken over
$\R^n\times\R^n$, and $C$ denotes a positive constant depending
only on $n,s,p,q$, which may vary from line to line.
Additional dependencies are indicated by subscripts.

\subsection{Weak solutions, Harnack inequalities and local regularity}\label{sec:weak}

We define the tail space to adapt to the fractional $p$-Laplacian by 
\[L^{p-1}_{sp}(\R^n)=
 \left\{v:\R^n\to\R~\text{measurable}~:\int_{\R^n}\frac{|v(y)|^{p-1}}{(1+|y|)^{n+sp}}\,dy<\infty.\right\}
\]
For $u\in W^{s,p}_{\rm loc}(\Omega)\cap L^{p-1}_{sp}(\R^n)$ and $g\in L^1_{\rm loc}(\Omega)$, we call $u$  a weak solution of  $L_{s,p}u=g$ if
\begin{equation}\label{eq:weak}
 \iint_{\R^n\times\R^n}
 \frac{J_p(u(x)-u(y))(\varphi(x)-\varphi(y))}{|x-y|^{n+sp}}\,dx\,dy
 =\int_\Omega g\varphi\,dx,~\forall\varphi\in C_c^\infty(\Omega).
\end{equation}
We denote the left-hand side by $\langle L_{s,p}u,\varphi\rangle$. 
$u$ is called a weak supersolution if
\[\langle L_{s,p}u,\varphi\rangle\ge\int_\Omega g\varphi,~\forall\varphi\in C_c^\infty(\Omega),\varphi\geq0.\]
Throughout, a nonnegative solution is understood to be
nonnegative almost everywhere in $\R^n$, even when
the equation is posed only in $\Omega$.

The following are regularity and Harnack estimates on balls.
\begin{lemma}[Kim and Lee, {\cite[Theorems~3.7--3.8]{KL}}]\label{known:reg}
Suppose $1\le\dfrac{n}{sp}<h<\infty,~V,f\in L^h(B_{2r})$ and $v$ is a weak solution of $L_{s,p}v=V(x)J_p(v)+f(x)$ in $B_{2r}$. Then $v$ has a locally H\"older continuous representative. If $v\ge0$ on $\R^n$ and $f=0$, then
\[
 \sup_{B_r}v\le C\inf_{B_r}v,\qquad
 C=C\!\left(n,s,p,h,(2r)^{sp-n/h}\|V\|_{L^h(B_{2r})}\right).
\]
\end{lemma}

We shall use the continuous representative of $u$ and test the equation with cutoffs of $u$. To do this, we need the following lemma.

\begin{lemma}\label{fw:regularity}
Let $p-1<q<p_s^*-1$ and let $u$ be a nonnegative weak solution of $L_{s,p}u=u^q$ in $\Omega$. Then $u$ is locally H\"older continuous after modification on a null set, and \eqref{eq:weak} with $g=u^q$ holds for every $\varphi\in W^{s,p}(\R^n)$ with compact support in $\Omega$.
\end{lemma}
\begin{proof}
If $sp>n$, the fractional Morrey inequality \cite[Theorem~8.2]{Hitch} yields local H\"older continuity. Otherwise, $sp\le n$, denoting $V=u^{q-p+1}$, the equation is $L_{s,p}u=Vu^{p-1}$. If $sp<n$, fractional Sobolev embedding \cite[Theorem~6.7]{Hitch} implies $V\in L^h_{\rm loc}$ with
\[
 h=\frac{p_s^*}{q-p+1}>\frac{p_s^*}{p_s^*-p}=\frac n{sp}.
\]
If $sp=n$, local embedding into every $L^t$ with $t<\infty$ implies $V\in L^h_{\rm loc}$ for every finite $h>1$ \cite[Theorem~6.10]{Hitch}. In both cases, Lemma~\ref{known:reg} yields local H\"older continuity.

To extend the test function to $\varphi\in W^{s,p}(\R^n)$ with compact support in $\Omega$, choose a compact $K$ and a bounded smooth open set $D$ such that
\[\operatorname{supp}\varphi\subset\operatorname{int}K\subset K\Subset D\Subset\Omega.\]
Then we estimate the weak formula as
\begin{align*}
    |\langle L_{s,p}u,\varphi\rangle|\leq&\iint_{\R^n\times\R^n}\frac{|u(x)-u(y)|^{p-1}|\varphi(x)-\varphi(y)|}{|x-y|^{n+sp}}\,dx\,dy\\
    \leq&\left(\iint_{D\times D}+2\iint_{K\times D^c}\right)\frac{|u(x)-u(y)|^{p-1}|\varphi(x)-\varphi(y)|}{|x-y|^{n+sp}}\,dx\,dy\\
    \le&[u]_{W^{s,p}(D)}^{p-1}[\varphi]_{W^{s,p}(D)}+C_{u,K,D}\|\varphi\|_{L^1(K)}.
\end{align*}
Here we use $|x-y|^{-n-sp}\le C_{K,D}(1+|y|)^{-n-sp}$ on $K\times D^c$ and $u\in L^{p-1}_{sp}$. In the right-hand side, $u^q$ is locally bounded since $u$ is continuous. Finally, taking $C^\infty_c(\operatorname{int}K)\ni\varphi_j\stackrel{W^{s,p}}{\longrightarrow}\varphi$, passing to the limit in \eqref{eq:weak} proves the assertion.
\end{proof}

Since $L_{s,p}u=u^q\ge0$, weak Harnack estimates apply on every interior ball.
\begin{lemma}[Weak Harnack inequality, {\cite[Theorem~3.2]{KLweak}}]\label{lem:pointwise}
Let $v\ge0$ on $\R^n$ be a weak supersolution of $L_{s,p}v\ge0$ in $B_{2r}$. Then
\begin{equation}\label{mass:weak}
 \left(\frac1{|B_{3r/2}|}\int_{B_{3r/2}}v^t\right)^{1/t}
 \le C_t\mathop{\rm ess\,inf}_{B_r}v .
\end{equation}
Here $0<t<q_S$ if $sp<n$, and $0<t<\infty$ if $sp\ge n$.
\end{lemma}

\subsection{Local $L^q$ mass and cut energy estimates}\label{sec:balls}
The tail estimate for nonnegative supersolutions is due to Liao \cite[Theorem~7.2 and Remark~7.1]{Liao}, in the ball formulation of Lee \cite[Theorem~3.1]{TailInf}. For the current problem, testing the equation by a cutoff yields the tail estimate as well, together with the bound for the source on $B_{5r/4}$.
\begin{lemma}\label{lem:ball}
Suppose $p-1<q<p_s^*-1$ and $u$ is a continuous nonnegative weak solution of $L_{s,p}u=u^q$ in $\Omega$. For $B_{2r}(x_0)\subset\Omega$ and $m=\inf_{B_r(x_0)}u$,
\begin{equation}\label{mass:tail}
 \int_{B_{5r/4}(x_0)}u^q+
 r^n\int_{|y-x_0|>r}\frac{u(y)^{p-1}}{|y-x_0|^{n+sp}}\,dy
 \le C r^{n-sp}m^{p-1}.
\end{equation}
Consequently, for $\beta=sp/(q-p+1)$,
\begin{equation}\label{mass:growth}
 m\le C r^{-\beta},\qquad
 \int_{B_{5r/4}(x_0)}u^q\le C r^{n-\beta q}.
\end{equation}
\end{lemma}
\begin{proof}
    Passing through a translation, assume $x_0=0$. Denote $D=B_{3r/2},\,m=\inf_{B_r}u,$ and choose $0\le\eta\le1$ in $C_c^\infty(D)$, equal to one in $B_{5r/4}$, with $|\nabla\eta|\le C/r$ and $\operatorname{dist}(\operatorname{supp}\eta,D^c)\ge cr$.
	
	Testing the equation by $\eta$, since $\eta=0$ outside $D$, we have
	$$\int u^q\eta=\iint_{D\times D}\frac{J_p(u(x)-u(y))(\eta(x)-\eta(y))}{|x-y|^{n+sp}}dx\,dy+2\int_D\eta(x)\int_{D^c}\frac{J_p(u(x)-u(y))}{|x-y|^{n+sp}}dy\,dx.$$
	
	For $a,b\geq 0$,
	$$J_p(a-b)\leq\begin{cases}
		a^{p-1}\leq 2a^{p-1}-2^{1-p}b^{p-1},~b\leq 2a;\\
		-(b/2)^{p-1}\leq 2a^{p-1}-2^{1-p}b^{p-1},~b>2a.
	\end{cases}$$
	Applying this estimate to $a=u(x),b=u(y)$ in the last term, we derive
	\begin{align*}
		&\int u^q\eta+c\int_D\eta(x)\int_{D^c}\frac{u(y)^{p-1}}{|x-y|^{n+sp}}dy\,dx\\
        \leq&
		\iint_{D\times D}\frac{|u(x)-u(y)|^{p-1}|\eta(x)-\eta(y)|}{|x-y|^{n+sp}}\,dx\,dy+C\int_{D}\eta(x)u(x)^{p-1}\int_{D^c}\frac{dy}{|x-y|^{n+sp}}dx.
	\end{align*}
    We estimate each side of above inequality to derive \eqref{mass:tail}.

	Kim, Lee and Lee \cite[Lemma~4.2, (4.1)]{KLL} estimated the first term on the right-hand side
	\[
	\iint_{D\times D}
	\frac{|u(x)-u(y)|^{p-1}|\eta(x)-\eta(y)|}
	{|x-y|^{n+sp}}\,dx\,dy
	\le Cr^{n-sp}m^{p-1}.
	\]
	In the second term on the right-hand side, since $\operatorname{supp}\eta$ and $D^c$ have a positive distance,
	$$\int_{D^c}\frac{dy}{|x-y|^{n+sp}}\leq Cr^{-sp}.$$
	Weak Harnack inequality (Lemma~\ref{mass:weak}) implies
	$$Cr^{-sp}\int_{D}u^{p-1}\leq Cr^{n-sp}m^{p-1}.$$
	
	In the second term on the left-hand side, for $x\in B_r$ and $y\in D^c$, we have 
	$\eta(x)=1$ and $|x-y|\le5|y|/3$. Hence
	$$\int_D\eta(x)\int_{D^c}\frac{u(y)^{p-1}}{|x-y|^{n+sp}}dy\,dx\ge c\int_{B_r}\int_{D^c}\frac{u(y)^{p-1}}{|y|^{n+sp}}dy\,dx\ge cr^n\int_{|y|>3r/2} \frac{u(y)^{p-1}}{|y|^{n+sp}}\,dy.$$
    Compared to the second term of \eqref{mass:tail}, the remaining integral is
	\[
	r^n\int_{D\setminus B_r}
	\frac{u(y)^{p-1}}{|y|^{n+sp}}\,dy
	\le r^{-sp}\int_Du^{p-1}\,dy
	\le Cr^{n-sp}m^{p-1}.
	\]
	Since $\eta=1$ on $B_{5r/4}$, we obtain \eqref{mass:tail}.
	
	Finally, \eqref{mass:growth} is a consequence of \eqref{mass:tail} and the simple estimate $\displaystyle |B_r|m^q\leq\int_{B_r}u^q$.
\end{proof}

To adapt with Lemma~\ref{bd:balance} in the proof of Proposition~\ref{prop:integral}, the coefficient of $\int\psi^p u^{q+1}$ in the energy bound is supposed to be arbitrarily close to one. For this purpose, we test the equation by $\psi^p u$.
\begin{lemma}\label{lem:cut}
Let $u$ be as in Lemma~\ref{lem:ball}. Fix $B_t\Subset\Omega$ and $0<d<t$. Suppose $\psi\in C^\infty_c(B_{t-d})$ satisfies $0\le\psi\le1$ and $|\nabla\psi|\le A/d$. Then, for every $\varepsilon>0$,
\begin{equation}\label{def:bound}
 E(\psi u)\le (1+\varepsilon)\int \psi^p u^{q+1}\,dx+
 C_{\varepsilon,A}d^{-sp}\int_{B_t}u^p\,dx .
\end{equation}
\end{lemma}
\begin{proof}
By Lemma~\ref{fw:regularity}, $u\psi^p$ is an admissible test. Write
$a=u(x)$, $b=u(y)$, $h=\psi(x)$, $k=\psi(y)$ and $D=ha-kb$. Then
$E(\psi u)-\int\psi^p u^{q+1}$ is the integral of
\begin{equation}\label{def_Q}
 Q=|D|^p-J_p(a-b)(h^p a-k^p b)
\end{equation}
against $|x-y|^{-n-sp}\,dx\,dy$.

First let $x,y\in B_t$. By symmetry we assume $h\ge k$. We reformulate
$$Q=|D|^p-|k(a-b)|^p-aJ_p(a-b)(h^p-k^p).$$
For the first two terms, since $D-k(a-b)=a(h-k)$, convexity of $|\cdot|^p$, comparing the function with the tangent at $D$, implies
$$|D|^p-|k(a-b)|^p\le p|D|^{p-1}a(h-k).$$
In the last term, $h^p-k^p\le ph^{p-1}(h-k)$ and $h|a-b|=|D-b(h-k)|\le |D|+b(h-k)$. Thus, for $0<\eta<1$, Young's inequality yields
$$Q\le p a(h-k)\bigl(|D|^{p-1}+\bigl(|D|+b(h-k)\bigr)^{p-1}\bigr) \le \eta |D|^p+C_{p,\eta}(a^p+b^p)(h-k)^p .$$
As $|h-k|\le \min\{1,A|x-y|/d\}$, the integral of the last term over $B_t\times B_t$ is at most $C_{p,\eta,A}d^{-sp}\int_{B_t}u^p$. Indeed,
\[
 \int_0^\infty\min\{1,r/d\}^p\frac{dr}{r^{1+sp}}
 =d^{-p}\int_0^d r^{p-1-sp}\,dr+\int_d^\infty r^{-1-sp}\,dr
 =\left(\frac1{p-sp}+\frac1{sp}\right)d^{-sp}.
\]

For the pairs $(x,y)\notin B_t\times B_t$, it suffices by symmetry to take $x\in\operatorname{supp}\psi$ and $y\notin B_t$. Then $k=0$, $|x-y|\ge d$ and
\[
 Q=h^pa\bigl(a^{p-1}-J_p(a-b)\bigr)\le a^p+a|b-a|^{p-2}(b-a) \le a^p+a b^{p-1}.
\]
Since $B_d(x)\subset B_t$, \eqref{mass:tail} at radius $d/2$ implies
\[
 \int_{B_t^c}\frac{a^p+a u(y)^{p-1}}{|x-y|^{n+sp}}\,dy
 \leq\int_{B_d(x)^c}\frac{a^p+a u(y)^{p-1}}{|x-y|^{n+sp}}\,dy
 \le C d^{-sp}\bigl(a^p+a(\inf_{B_{d/2}(x)}u)^{p-1}\bigr)
 \le C d^{-sp}a^p .
\]

Integrating \eqref{def_Q} over $\R^n\times\R^n$ against $|x-y|^{-n-sp}dx\,dy$ yields
$$\iint_{\R^n\times\R^n}Q\leq\iint_{B_t\times B_t}Q+2\int_{B_t\times(B_t^c)}Q\leq\eta\iint_{\R^n\times\R^n}|D|^p+C_{p,\eta,A}d^{-sp}\int_{B_t}u^p,$$
which, together with $\iint|D|^p|x-y|^{-n-sp}dx\,dy=E(\psi u)$, yields
\[
 (1-\eta)E(\psi u)\le \int\psi^p u^{q+1}
       +C_{p,\eta,A}d^{-sp}\int_{B_t}u^p .
\]
Take $\eta=\varepsilon/(1+\varepsilon)$ to obtain \eqref{def:bound}.
\end{proof}

\subsection{The finite-energy potential}
If $n>sp$, the completion of $C_c^\infty(\R^n)$ under $[\,\cdot\,]_{s,p}$ is
\[
 D^{s,p}(\R^n)=\{v\in L^{p_s^*}(\R^n):[v]_{s,p}<\infty\}
\]
by \cite[Theorem~2.1]{Brasco}. For the truncated source $u^q\mathbf1_{B_R}$ in Section~\ref{sec:integral}, the minimizer below is continuous and vanishes at infinity. 
\begin{lemma}\label{lem:potential}
Suppose $sp<n$, $g\ge0$ is bounded and has compact support. Let
\[\mathcal{F}(v):=\frac1p E(v)-\int_{\R^n}gv.\]
Then  $\gamma_{s,p}(g):=\min\limits_{v\in D^{s,p}(\R^n)}\mathcal{F}(v)$ is attained by a unique nonnegative function $z$. It satisfies
\begin{equation}\label{fw:identity}
 L_{s,p}z=g,\qquad E(z)=\int gz,\qquad
 p\int gv\le(p-1)E(z)+E(v)\quad\forall v\in D^{s,p}(\R^n).
\end{equation}
The solution $z$ is continuous. If $\operatorname{supp}g\subset\overline B_R$, then
\begin{equation}\label{fw:wupper}
 z(x)\le C\|g\|_1^{1/(p-1)}(|x|-R)^{-(n-sp)/(p-1)}\qquad(|x|>R).
\end{equation}
In particular $z\in C_0(\R^n)$, the space of continuous functions vanishing at infinity.
\end{lemma}
\begin{proof}
Since $g$ is bounded and compactly supported, $g\in L^{(p_s^*)'}$ with $(p_s^*)'=p_s^*/(p_s^*-1)$. H\"older's inequality and the Sobolev inequality imply
\[
 \left|\int gv\right|\le\|g\|_{(p_s^*)'}\|v\|_{p_s^*}
 \le C\|g\|_{(p_s^*)'} E(v)^{1/p}.
\]
Let $\{v_j\}\subset D^{s,p}(\R^n)$ be such that $\mathcal{F}(v_j)\to\gamma_{s,p}(g)$. Then $\{E(v_j)\}$ is bounded. Since $D^{s,p}(\R^n)$ is reflexive, without loss of generality we assume $v_j\stackrel{D^{s,p}}{\rightharpoonup}z$. Then
\[E(z)\leq\liminf_{j\to\infty}E(v_j),\quad\int_{\R^n}gz=\lim_{j\to\infty}\int_{\R^n}gv_j,\]
so $\mathcal{F}(z)\leq\gamma_{s,p}(g)$, i.e. $z$ is a minimizer. Since $\mathcal{F}$ is strictly convex, the minimizer is unique. Since $E(|z|)\le E(z)$ and $\int g|z|\ge\int gz$, uniqueness gives $z\ge0$. 

For any $\varphi\in D^{s,p}(\R^n)$, $0=\dfrac{d}{dt}\big|_{t=0}\mathcal{F}(z+t\varphi)$ yields $\langle L_{s,p}z,\varphi\rangle=\int g\varphi$. Taking $\varphi=z$, we obtain $E(z)=\int gz$. Given any $v\in D^{s,p}(\R^n)$, $\mathcal{F}(z)\leq\mathcal{F}(v)$ implies \eqref{fw:identity}.

Since $z\in L^{p_s^*}$, H\"older's inequality yields
\[
 \int_{\R^n}\frac{z(y)^{p-1}}{(1+|y|)^{n+sp}}\,dy
 \le C\|z\|_{p_s^*}^{p-1}.
\]
Since $g$ is bounded and has compact support, Lemma~\ref{known:reg} with $V=0$ gives a continuous representative of $z$. To prove \eqref{fw:wupper}, by the upper Wolff-potential estimate of the superharmonic function $z$ of Kim, Lee and Lee \cite[Theorem~1.2,2.10(i)]{KLL}, in $B_{2\rho}(x)$, we obtain
\[ z(x)\le C\left[\inf_{B_\rho(x)}z+\int_0^{2\rho}\left(t^{sp-n}\int_{B_t(x)}g(y)\,dy\right)^{1/(p-1)}\frac{dt}{t} +\operatorname{Tail}(z;x,\rho)\right].
\]
$z\in L^{p_s^*}(\mathbb R^n)$ implies $\inf\limits_{B_\rho(x)}z\to0$. For the tail, set \(a=p_s^*/(p-1)\) and \(a'=a/(a-1)\). By H\"older's inequality and polar coordinates,
\begin{align*}
&\operatorname{Tail}(z;x,\rho)^{p-1}
=\rho^{sp}\int_{|y-x|>\rho}
  \frac{|z(y)|^{p-1}}{|y-x|^{n+sp}}\,dy\\
\le&\rho^{sp}\|z\|_{L^{p_s^*}(\mathbb R^n)}^{p-1}
  \left(\int_{|h|>\rho}|h|^{-(n+sp)a'}\,dh\right)^{1/a'}
 =C\|z\|_{L^{p_s^*}(\mathbb R^n)}^{p-1}\rho^{-n(p-1)/p_s^*}.
\end{align*}
For $|x|>R$, the inner integral vanishes when $t<|x|-R$. Since \(g\ge0\), sending $\rho\to\infty$ truncated Wolff integral gives
\[z(x)\le C\int_{|x|-R}^\infty\left(t^{sp-n}\int_{B_t(x)}g(y)\,dy\right)^{1/(p-1)}\frac{dt}{t}\le C\|g\|_{L^1}^{\tfrac{1}{p-1}}(|x|-R)^{-\tfrac{n-sp}{p-1}}.\]
\end{proof}

\section{The local integral estimate}\label{sec:integral}

By \eqref{mass:growth}, for $p-1<q<p_s^*-1$ 
, we have
\[
 \left(\frac{1}{|B_r|}\int_{B_r}u^q\,dx\right)^{1/q}
 \le Cr^{-\beta},\qquad \beta=\frac{sp}{q-p+1}.
\]
The following proposition shows that the same decay rate holds
for the $L^{q+1}$ average of $u$. This improvement is crucial
when $sp<n$ and $q_S<q<q_C$, since
\[
 n-\beta q>0,\qquad n-\beta(q+1)<0.
\]


\begin{proposition}\label{prop:integral}
Let $p-1<q<p_s^*-1$ and $\beta=sp/(q-p+1)$. If $u$ is a nonnegative weak solution of $L_{s,p}u=u^q$ in $\Omega$, then for every $B_{2r}(x_0)\subset\Omega$,
\begin{equation}\label{eq:puremass}
 \int_{B_r(x_0)}u^{q+1}\,dx\le C r^{n-\beta(q+1)},\qquad C=C(n,s,p,q).
\end{equation}
\end{proposition}

If $sp\ge n$, apply \eqref{mass:weak} with $t=q+1$ and restrict the integral to $B_r(x_0)$. Then \eqref{mass:growth} implies
\[
 \left(\frac1{|B_r|}\int_{B_r(x_0)}u^{q+1}\right)^{1/(q+1)}
 \le C\inf_{B_r(x_0)}u\le C r^{-\beta}.
\]
This proves the proposition for $sp\ge n$.

Now, assume $sp<n$. By \eqref{eq:scaling}, it suffices to prove $\int_{B_1}u^{q+1}\le C$ whenever $B_2\subset\Omega$. For $1\le R\le 5/4$, define
\[
 g_R=u^q\mathbf1_{B_R},\qquad F(R)=\int_{B_R}u^{q+1}.
\]
By Lemma~\ref{fw:regularity}, $u$ is continuous on $\overline B_R$, hence $g_R$ is bounded. Denote by $z_R$ the finite-energy solution of $L_{s,p}z_R=g_R$ given by Lemma~\ref{lem:potential}. Given $\psi\in C_c^\infty(\Omega)$ with $\psi=1$ on $B_R$, taking $v=\psi u$ in \eqref{fw:identity} yields
\begin{equation}\label{def:comparison}
 pF(R)=p\int g_R\psi u\le(p-1)E(z_R)+E(\psi u).
\end{equation}
Lemma~\ref{lem:cut} dominates $E(\psi u)$. To estimate $E(z_R)$, we apply the continuous Steiner symmetrization to the source and its potential in any direction. Then we average the directions to derive an upper bound in terms of $L^q$ mass on balls.

\subsection{Variation in one direction}\label{dir:section}
At the beginning of this subsection, we first fix a unit vector $e$. Write $x=y+te$, where $t=x\cdot e$ and $y=x-te\in e^\perp$. We keep $y$ fixed and identify the line $y+\R e$ with $\R$, with $y\in e^\perp$ corresponding to the coordinate $t=0$.

We recall Brock's continuous Steiner symmetrization \cite{Brock,Brock00}, deforming a bounded open set $U$ continuously to its symmetrization $U_\tau$ along time $\tau$, with the following properties:
\begin{itemize}
    \item Equimeasurability: $|U_\tau|=|U|$;
    \item Monotonicity: $V\subset U\implies V_\tau\subset U_\tau$;
    \item Semi-group in parameter: $U_{\tau+\tau'}=(U_\tau)_{\tau'}$.
\end{itemize}
We begin with a bounded open interval of midpoint $c$ and half-length $b$. At time $\tau>0$, it moves according to
\begin{equation}\label{Steiner_interval}
 (c-b,c+b)\quad\longmapsto\quad(c-b,c+b)_\tau=(\mathrm{e}^{-\tau}c-b,\mathrm{e}^{-\tau}c+b).
\end{equation}
Its midpoint moves toward $0$ and its length stays fixed. If $U=\bigcup\limits_{j=1}^k(c_j-b_j,c_j+b_j)$, each interval moves by \eqref{Steiner_interval} when $\displaystyle\tau<\tau_1:=\min\left\{\log\frac{|c_i-c_j|}{b_i+b_j}:1\leq i<j\leq k\right\}$
and $U_\tau=\bigcup\limits_{j=1}^k(c_j-b_j,c_j+b_j)_\tau$. At time $\tau_1$, whenever two intervals meet, they form a single interval of their combined length. We identify sets that differ by a null set. Thus $U_{\tau_1}=\bigcup\limits_{j=1}^{k_1}(c_j^1-b_j^1,c_j^1+b_j^1)$. The iteration of the process stops in finite steps and results in an interval moving to the usual Steiner symmetrization $U_\infty$. 
For an arbitrary bounded open $U$, we write $U=\bigcup\limits_{j=1}^\infty U_j$, where each $U_j$ is a union of finite intervals and $U_j\subset U_{j+1}$. Then $U_\tau=\bigcup\limits_{j=1}^\infty(U_j)_\tau$, again an increasing union of subsets with finite components.

Next, we introduce the continuous Steiner symmetrization of a function $f\ge0$ such that $\{f>\ell\}$ is bounded and open for each $\ell>0$. On the line through $y$ let
\[
 U_\ell(y)=\{t\in\R:f(y+te)>\ell\},\quad f(y+te)=\int_0^\infty\mathbf1_{U_\ell(y)}(t)\,d\ell.
\]
The rearranged function $f_\tau$ is supposed to have $(U_\ell(y))_\tau$ as its section above height $\ell$ \cite[(2.7)]{Brock16}. Since the symmetrization preserves inclusion, $(U_\ell(y))_\tau\subset(U_k(y))_\tau$ if $\ell>k$. They determine the value of $f_\tau$ through
\begin{equation}\label{superlevelset}
    f_\tau(y+te)=\int_0^\infty \mathbf1_{(U_\ell(y))_\tau}(t)\,d\ell.
\end{equation}

We shall apply the variational inequality \eqref{fw:identity} after rearranging $g_R$ and $z_R$ in direction $e$. The following lemma provides the two estimates we need. For a related energy estimate with intervals moving at unit speed, see \cite[Theorem~1.1 and Remark~2.4]{DV}.
\begin{lemma}\label{dir:rearrange}
Suppose $sp<n$. Let $g\ge0$ be bounded with compact support and open positive superlevel sets, and let $z\in D^{s,p}(\R^n)\cap C_0(\R^n)$ be nonnegative. Under continuous Steiner symmetrization in direction $e$, $w=z_\tau$ satisfies $w\in D^{s,p}(\R^n)$ and
\[
 \int g_\tau w\ge\int gz,\qquad E(w)\le E(z).
\]
\end{lemma}
\begin{proof}
For $\delta>0$, since $z\in C_0(\R^n)$, the function $(z-\delta)_+$ is bounded and compactly supported. Its rearrangement is $(w-\delta)_+$ by \eqref{superlevelset}. Since $g,(z-\delta)_+\in L^2(\R^n)$, Brock's Hardy--Littlewood inequality \cite[(2.13)]{Brock16} implies
\[  \int g_\tau(w-\delta)_+\ge\int g(z-\delta)_+ . \]
Letting $\delta\downarrow0$ derives the first inequality by monotone convergence.

Next, we prove that $E(w)\le E(z)$. We use the sliding-interval argument of Brascamp, Lieb and Luttinger \cite{BLL}, as presented in the proof of \cite[Theorem~4.1, pp.~33--34]{Burchard}. For bounded open sets $U,V\subset\R$ and $d>0$, it states
\begin{equation}\label{interval_ineq}
 \int_{U_\tau}\int_{V_\tau}\mathbf1_{\{|r-s|<d\}}\,ds\,dr
 \ge
 \int_U\int_V\mathbf1_{\{|r-s|<d\}}\,ds\,dr .
\end{equation}
Indeed, first assume $U,V\subset\mathbb R$ are bounded open sets with finite component. For each component $U_i$ of $U$ and component $V_j$ of $V$, suppose the center of $(U_i)_\tau$ and $(V_j)_\tau$ is of distance $h(\tau)$, then
\[\int_{(U_i)_\tau}\int_{(V_j)_\tau}\mathbf1_{\{|r-s|<d\}}\,ds\,dr =\int_{h(\tau)-d}^{h(\tau)+d}\min\big\{|(U_i)_\tau|,|(V_j)_\tau|,\big(\frac{|(U_i)_\tau|+|(V_j)_\tau|}{2}-|v|\big)_+\big\}\,dv\]
is increasing in $\tau$. Summing over component pairs shows \eqref{interval_ineq} between contacts The endpoints moves continuously, and merging changes the union at most at the contact points. Thus the sets vary continuously in measure, and the left-hand side of \eqref{interval_ineq} is continuous at merges. For general bounded open sets, choose increasing finite unions $U^j\uparrow U$ and $V^j\uparrow V$. Passing to the limit yields the assertion.

For $\varepsilon>0$, set
\[  K_\varepsilon(h)=(\varepsilon^2+|h|^2)^{-(n+sp)/2}. \]
Write $A_\lambda=\{z>\lambda\}$, the superlevel set of $z$, so that $(A_\lambda)_\tau=\{w>\lambda\}$. To apply \eqref{interval_ineq}, write $x=\xi+re$ and $y=\eta+se$, with $\xi,\eta\in e^\perp$. Fixing $\xi,\eta$, whenever $\alpha>0$ is small enough, for $r,s\in\R$ we have
\[
 K_\varepsilon(x-y)>\alpha\quad\Longleftrightarrow\quad(r-s)^2<\alpha^{-2/(n+sp)}-\varepsilon^2-|\xi-\eta|^2.
\]
This is precisely a condition of the form $|r-s|<d$. Set $U:=\{r:\xi+re\in A_\lambda\}$ and $V:=\{s:\eta+se\in A_t\}$. Applying \eqref{interval_ineq} to the level set of $K_\varepsilon(x-y)$ at $\alpha$ and integrating in $\alpha$, by $K_\varepsilon=\int_0^\infty\mathbf1_{\{K_\varepsilon>\alpha\}}\,d\alpha$, we obtain
\[\int_{U_\tau}\int_{V_\tau}K_\varepsilon(x-y)ds\,dr\geq\int_U\int_VK_\varepsilon(x-y)ds\,dr.\]
Then integrating in $\xi,\eta$, we obtain, for $\lambda>t>0$,
\[
 \iint_{(A_\lambda)_\tau\times(A_t)_\tau}K_\varepsilon(x-y)\,dx\,dy
 \ge
 \iint_{A_\lambda\times A_t}K_\varepsilon(x-y)\,dx\,dy .
\]
If we integrate the same integrand on $A_\lambda\times\R^n$, both integrals equal
$|A_\lambda|\|K_\varepsilon\|_1$, since
$|(A_\lambda)_\tau|=|A_\lambda|$. This quantity is finite because
$z\in C_0(\R^n)$, $\lambda>0$, and $K_\varepsilon\in L^1(\R^n)$.
Subtracting from this common value gives
\[
 \iint_{\{w(x)>\lambda,\,w(y)\le t\}}K_\varepsilon(x-y)\,dx\,dy
 \le
 \iint_{\{z(x)>\lambda,\,z(y)\le t\}}K_\varepsilon(x-y)\,dx\,dy .
\]

To recover the energy, multiply this inequality by
$p(p-1)(\lambda-t)^{p-2}$ and integrate over $0<t<\lambda$. If $w(y)<w(x)$,
the integral in $(t,\lambda)$ on the left-hand side is equal to
\[
 p(p-1)\int_{w(y)}^{w(x)}\int_{w(y)}^\lambda(\lambda-t)^{p-2}\,dt\,d\lambda
 =p\int_{w(y)}^{w(x)}(\lambda-w(y))^{p-1}\,d\lambda
 =\bigl(w(x)-w(y)\bigr)^p.
\]
Otherwise it vanishes. Similarly, the integral in $(t,\lambda)$ on the right-hand side is $\bigl(z(x)-z(y)\bigr)_+^p$. Thus, Tonelli's theorem yields
\[
 \iint K_\varepsilon(x-y)(w(x)-w(y))_+^p\,dx\,dy\le\iint K_\varepsilon(x-y)(z(x)-z(y))_+^p\,dx\,dy .
\]
Since $K_\varepsilon(x-y)=K_\varepsilon(y-x)$, we interchange $x$ and $y$ and add the two inequalities to obtain
\[
 \iint K_\varepsilon(x-y)|w(x)-w(y)|^p\,dx\,dy\le\iint K_\varepsilon(x-y)|z(x)-z(y)|^p\,dx\,dy .
\]
For $x\ne y$, $K_\varepsilon(x-y)\uparrow |x-y|^{-n-sp}$ as $\varepsilon\downarrow0$. Monotone convergence yields $E(w)\le E(z)$. Finally, equimeasurability gives $\|w\|_{p_s^*}=\|z\|_{p_s^*}<\infty$. Together with the energy bound, this yields $w\in D^{s,p}(\R^n)$.
\end{proof}

In the following, we first stretch each line by $A_a(y+te)=y+ate$, with $a=\mathrm{e}^\tau\ge1$, then apply the continuous Steiner symmetrization. We denote the image of $U$ by $U^a$. The choice $a=\mathrm{e}^\tau$ gives $\mathrm{e}^{-\tau}ac=c$, so a single interval $(c-b,c+b)$ deforms to $(c-ab,c+ab)\supset(c-b,c+b)$. If $U$ is a bounded open set, for each component interval $I$ of $U$, $I\subset I^a$ and $aI\subset aU$ imply $I^a\subset U^a$. Taking the union over $I$ yields
\begin{equation}\label{U_to_Ua}
    U\subset U^a,\qquad |U^a\setminus U|=|U^a|-|U|=|aU|-|U|=(a-1)|U|.
\end{equation}

For the source $g_R=u^q\mathbf1_{B_R}$, since $u\in C(B_R)$, the super-level sets of $g_R$ are open, which allows us to define $G_{\tau,e}:=(g_R\circ A_{1/a})_\tau$. The section in direction $e$ of the super-level set of $G_{\tau,e}$ at $\ell$ is $U_\ell(y)^a$. By \eqref{U_to_Ua}, $G_{\tau,e}\ge g_R$. Moreover, integrating the level lengths on a fixed line gives
\begin{equation}\label{dir:linegain}
    \int_{\R}(G_{\tau,e}-g_R)(y+te)\,dt=\int_0^\infty |U_\ell(y)^a\setminus U_\ell(y)|\,d\ell=(a-1)\int_{\R}g_R(y+te)\,dt.
\end{equation}
Integrating also in $y\in e^\perp$, we obtain
\begin{equation}\label{dir:gain}
    G_{\tau,e}\ge g_R\quad\text{a.e.},\qquad\int_{\R^n}(G_{\tau,e}-g_R)\,dx=(a-1)\int_{\R^n}g_R\,dx .
\end{equation}
Note that $\operatorname{supp}G_{\tau,e}\subset\overline{A_aB_R}$. We apply the same deformation to $z_R$. The change in the energy is determined by the angle between $x-y$ and the direction of stretching. 

The following lemma, which plays a key role in our analysis, relates the first variation of the fractional energy under directional stretching to the source increment $G_{\tau,e}-g_R$. 
\begin{lemma}\label{dir:main}
Fix a unit vector $e$ and write $z=z_R$ and $h=x-y$. Then
\begin{equation}\label{dir:average}
 \iint \frac{|z(x)-z(y)|^p}{|h|^{n+sp}}
 \left(1-\frac2p+\frac{n+sp}{p}\frac{(h\cdot e)^2}{|h|^2}\right)dx\,dy
 \le \liminf_{a\downarrow1}\frac{\int (G_{\tau,e}-g_R)z}{a-1}.
\end{equation}
\end{lemma}
\begin{proof}
Put $Z_a=z\circ A_{1/a}$, $v=(Z_a)_\tau$ and $G=G_{\tau,e}$. By a change of variables by $A_a$ and $|A_ah|\ge|h|$, we derive $\|Z_a\|_{p_s^*}^{p_s^*}=a\|z\|_{p_s^*}^{p_s^*}$ and $E(Z_a)\le a^2E(z)$. Thus $Z_a\in D^{s,p}$. Applying Lemma~\ref{dir:rearrange} to $Z_a$ and $g_R\circ A_{1/a}$, we obtain
\[
 E(v)\le E(Z_a),\qquad
 \int Gv\ge \int (g_R\circ A_{1/a})Z_a=a\int g_R z=aE(z).
\]
Since $\displaystyle\int g_Rv\le\bigl(1-\frac{1}{p}\bigr)E(z)+\frac{1}{p}E(v)\le E(z)+\frac{E(Z_a)-E(z)}{p}$ by \eqref{fw:identity}, subtraction yields
\begin{equation}\label{eq:energy_change}
 \frac{1}{a-1}\int(G-g_R)v\ge E(z)-\frac{E(Z_a)-E(z)}{p(a-1)} .
\end{equation}

We first replace the left-hand side of \eqref{eq:energy_change} by $\frac{1}{a-1}\int(G-g_R)z$ with an error of $o(1)$ as $a\downarrow1$. Only $B_{aR}$ contributes to the integral on the left. For any $\ell>0$, $(aU_\ell)_\tau=a(U_\ell)_\tau$ yields $v=z_\tau\circ A_{1/a}$ almost everywhere. If $1<a\le2$ and $x\in B_{aR}$, then $|A_{1/a}x-x|\le(a-1)R$ and both points lie in $B_{2R}$. Hence
\begin{align*}
 &\|v-z\|_{L^\infty(B_{aR})}
 \le \|v-Z_a\|_{L^\infty(B_{aR})}+\|Z_a-z\|_{L^\infty(B_{aR})}\\
 \le &\|z_\tau-z\|_{L^\infty(\R^n)}+
 \sup_{\substack{x,x'\in B_{2R}\\ |x-x'|\le(a-1)R}}|z(x)-z(x')|
 \longrightarrow0.
\end{align*}
The first term tends to zero by \cite[Lemma~4.4]{Brock00}, since $z\in C_0(\R^n)$ and $\tau=\log a$. The second tends to zero by uniform continuity. By \eqref{dir:gain},
\[\frac{1}{a-1}\int_{\R^n}(G_{\tau,e}-g_R)|v-z|\,dx\leq\|v-z\|_{L^\infty(B_{aR})}\int g_R\to0,~a\downarrow1.\]

To estimate the last term in \eqref{eq:energy_change}, put $\theta=(h\cdot e)/|h|$ for $h\ne0$. By a change of variables $X=A_ax,Y=A_ay$, the integral defining $E(Z_a)$ is
\[E(Z_a)=\iint_{\R^n\times\R^n}\frac{|Z_a(X)-Z_a(Y)|^p}{|X-Y|^{n+sp}}dX\,dY=\iint_{\R^n\times\R^n}\frac{|z(x)-z(y)|^p}{|h|^{n+sp}}\frac{a^2|h|^{n+sp}}{|A_ah|^{n+sp}}dx\,dy,\]
where $h=x-y$.
Since $|A_a h|^2=|h|^2[1+(a^2-1)\theta^2]$, we apply Taylor's formula to derive
\[
 \frac{a^2|h|^{n+sp}}{|A_a h|^{n+sp}}
 =\frac{a^2}{[1+(a^2-1)\theta^2]^{(n+sp)/2}}
 =1+(a-1)\bigl(2-(n+sp)\theta^2\bigr)+O((a-1)^2).
\]
The second derivative of the middle expression in $a$ is bounded on $[1,2]\times[-1,1]$, so the remainder is uniform in $\theta$. In the definition of $E(Z_a)$, the integration of the absolute value of the remainder is at most $C(a-1)^2E(z)$. Now \eqref{eq:energy_change} implies
\[o(1)+\frac{1}{a-1}\int(G-g_R)z\geq E(z)-\iint\frac{|z(x)-z(y)|^p}{|h|^{n+sp}}\frac{2-(n+sp)\theta^2}{p}dx\,dy+O(a-1).\]
Sending $a\downarrow 1$ completes the proof.
\end{proof}

\subsection{Averaging over chords and radii}\label{bd:section} In this subsection, we average \eqref{dir:average} in $e\in\mathbb{S}^{n-1}$ to estimate $E(z_R)$. For this purpose, we bound the integral of $(G_{\tau,e}-g_R)z$ on the right-hand side of \eqref{dir:average}. Recall that $\operatorname{supp}G_{\tau,e}\subset \overline{A_aB_R}$. Thus the integral outside $A_aB_R$ has no contribution. We use $g_R=u^q$ inside $B_R$. In $A_aB_R\setminus B_R$, we decompose the integral into lines parallel to $e$ and estimate $u$ on each line by its values at the intersection of this line and $B_R$. Then we take the integral average in $R$, corresponding to moving each endpoint of the chord along its line. We finally average over directions.

\begin{lemma}\label{bd:balance}
Suppose $B_2\subset\Omega$. Let $1\le\rho<t\le5/4$, $d=t-\rho$ and $U=u\mathbf1_{B_t}$. If $\psi$ is a smooth cutoff with compact support in $\Omega$ and $\psi=1$ on $B_{\rho+d/4}$, then
\begin{equation}\label{radius:pairs}
 (1+\delta)F(\rho)\le E(\psi u)+C+\frac Cd\iint_{\R^n\times\R^n}\frac{U(x)U(y)^q}{|x-y|^{n-1}}\,dx\,dy ,
\end{equation}
where $\displaystyle\delta=\frac{p-1}{1-1/p_s^*}\left(\frac1{q+1}-\frac1{p_s^*}\right)>0$.
\end{lemma}

\begin{proof}
Fix $\rho<R<\rho+d/4$. By \eqref{mass:growth} with $r=1$, $M:=\int_{B_R}u^q\le C$. To estimate the last term in \eqref{dir:average}, we claim $z_R\le u+C_0$ inside $B_{3/2}$. Indeed, if $|x|\ge3/2$, then $|x|-R\ge1/4$, so \eqref{fw:wupper} gives $z_R(x)\le C_0$ with $C_0$ independent of $u,R$.
Thus $z_R\le u+C_0$ outside $B_{3/2}$. On $B_2$ we have $L_{s,p}z_R=g_R\le u^q=L_{s,p}(u+C_0)$.
Weak comparison \cite[Lemma~3.5]{Liu2025} with $B_{3/2}\Subset B_2$, followed by continuity, gives $z_R\le u+C_0$ inside $B_{3/2}$.

Fix $e$ and write $G=G_{\tau,e}$. For $1<a<6/5$ we have $\operatorname{supp}G\subset B_{3/2}$. By \eqref{dir:gain},
\begin{equation}\label{lem3.4_1}
 \int(G-g_R)z_R\le(a-1)C_0M+\int(G-g_R)u .
\end{equation}
We estimate the last term $\int(G-g_R)u$. Inside $B_R$, $u=g_R^{1/q}$. Since $G\ge g_R$,
\[
 (G-g_R)g_R^{1/q}\le\int_{g_R}^{G}\ell^{1/q}\,d\ell
 =\frac q{q+1}\bigl(G^{1+1/q}-g_R^{1+1/q}\bigr).
\]
Integrating over $B_R$ and using $g_R=u^q$ there, we obtain
\[
 \int_{B_R}(G-g_R)u
 \le \frac{q}{q+1}
 \left(\int_{B_R}G^{1+1/q}-F(R)\right).
\]
By stretching and equimeasurability,
$\int_{\mathbb R^n}G^{1+1/q}=aF(R)$. Hence
\begin{equation}\label{lem3.4_2}
    \int_{B_R}(G-g_R)u\le \frac{q}{q+1}(a-1)F(R).
\end{equation}

In what follows, we estimate $\int_{A_aB_R\setminus B_R}Gu$. For $y\in e^\perp$, write
\[m_e(y)=\int_{\R}U(y+he)^q\,dh.\]
If $|y|<R$, the chord has endpoints
$x_\pm=y\pm s_R e$, where $s_R=\sqrt{R^2-|y|^2}$. Its enlarged interval on this line is $(-a s_R,a s_R)$. By \eqref{dir:linegain},
\[
 \int_{\R}(G-g_R)(y+he)\,dh
 =(a-1)\int_{\R}g_R(y+he)\,dh\le(a-1)m_e(y).
\]
Recall $1<a<6/5$. For any $h$ with $s_R<h<as_R$, we have $x=y+he\in A_aB_R\setminus B_R\subset B_{3/2}$ and $x=x_++(h-s_R)e$. Uniform continuity of $u$ on $\overline B_{3/2}$ implies $u(x)=u(x_+)+o(1)$ uniform in $y$ as $a\downarrow1$. Hence
\begin{align*}
    \int_{s_R<|h|<as_R}G(y+he)u(y+he)dh=&\int_{s_R<|h|<as_R}\big(G(y+he)-g_R(y+he)\big)u(y+he)dh\\
    \leq&(a-1)m_e(y)\big(u(x_+)+u(x_-)+o(1)\big).
\end{align*}
Then integration in $y\in e^\perp\cap B_R$ gives
\begin{equation}\label{lem3.4_3}
 \frac1{a-1}\int_{B_R^c}Gu
 \le \int_{|y|<R,\,y\in e^\perp}\bigl(u(x_+)+u(x_-)\bigr)m_e(y)\,dy
 +o(1).
\end{equation}
Denote the integral on the right by $J_e(R)$. The estimate above provides an upper bound for the left-hand side of \eqref{dir:average}. In fact, write $\operatorname{Av}_e$ for the mean over $\mathbb S^{n-1}$. For any $h\ne0$, rotational invariance yields $\operatorname{Av}_e(h\cdot e)^2=|h|^2/n$. Thus averaging the energy coefficient in \eqref{dir:average}, combined with estimates \eqref{lem3.4_1}, \eqref{lem3.4_2} and \eqref{lem3.4_3}, implies
\[
 1-\frac2p+\frac{n+sp}{np}=1-\frac{n-sp}{np}=1-\frac1{p_s^*},\qquad
 \left(1-\frac1{p_s^*}\right)E(z_R)
 \le \frac q{q+1}F(R)+C+\operatorname{Av}_e J_e(R).
\]
Dividing $1-\dfrac{1}{p_s^*}$ on both sides, recalling by \eqref{def:comparison} as follows,
\[ pF(R)=p\int g_R\psi u\le(p-1)E(z_R)+E(\psi u), \]
a substitution into \eqref{def:comparison} yields
\begin{equation}\label{F(R)_estimate}
 (1+\delta)F(R)\le E(\psi u)+C+C\operatorname{Av}_e J_e(R),
 \quad \delta=p-1-\frac{p-1}{1-1/p_s^*}\frac q{q+1}>0.
\end{equation}

We first take the integral average of $J_e(R)$ in $R$, keeping the direction $e$ fixed.
Recall that on the line $y+\R e$, with $y\in e^\perp$, the two endpoints
of the chord of $B_R$ are $y\pm s_Re$, where
$s_R=\sqrt{R^2-|y|^2}$. Thus
\[
 J_e(R)=\int_{\{y\in e^\perp:\,|y|<R\}}
 m_e(y)\bigl[u(y+s_Re)+u(y-s_Re)\bigr]\,dy .
\]
The factor $m_e(y)$ is independent of $R$. To integrate the two endpoint
values, fix $y$ and put $s=s_R\ge0$. Since $y\perp e$,
\[
 R=\sqrt{|y|^2+s^2},\qquad dR=\frac{s}{R}\,ds.
\]
As $R$ increases, $y+se$ and $y-se$ move along opposite halves of the
same line. Both points lie in $B_t$, since $R<\rho+d/4<t$, so $u=U$
at these points. By nonnegativity, we may extend the $s$-integral to
$(0,\infty)$. Hence
\[
 \int_{\substack{\rho<R<\rho+d/4\\R>|y|}}
 \bigl[u(y+s_Re)+u(y-s_Re)\bigr]\,dR
 \le \int_0^\infty\bigl[U(y+se)+U(y-se)\bigr]\,ds
 =\int_{\R}U(y+se)\,ds .
\]
Multiplying by $m_e(y)$ and integrating in $y$, we obtain
\begin{equation}\label{J_e(R)_average}
    \int_\rho^{\rho+d/4}J_e(R)\,dR\le \int_{e^\perp}\int_{\R}U(y+se)m_e(y)\,ds\,dy=\int_{\R^n}U(x)\int_{\R}U(x+he)^q\,dh\,dx .
\end{equation}
The last identity is due to the change of variable $x=y+se$ and $r=s+h$ which implies
\[
 m_e(y)=\int_{\R}U(y+re)^q\,dr=\int_{\R}U(x+he)^q\,dh .
\]

We now average in $e$. For fixed $x$, the integral over $h<0$ in
direction $e$ is equal to the integral over $h>0$ in direction $-e$.
The two therefore have the same spherical average. On $h>0$, use polar
coordinates $w=x+he$ about $x$. Then $h=|w-x|$ and
$dw=h^{n-1}\,dh\,d\sigma(e)$, so
\begin{align*}
 \operatorname{Av}_e\int_{\R}U(x+he)^q\,dh
 =\frac{2}{|\mathbb S^{n-1}|}
   \int_{\mathbb S^{n-1}}\int_0^\infty U(x+he)^q\,dh\,d\sigma(e)
 =\frac{2}{|\mathbb S^{n-1}|}
   \int_{B_t}\frac{u(w)^q}{|w-x|^{n-1}}\,dw .
\end{align*}
For $n=1$, the average assigns the weight $1/2$ to each of the two directions
and the kernel is $1$. Averaging both sides of \eqref{J_e(R)_average} in $e$ and substitute above estimate, by $U=u\mathbf1_{B_t}$, it follows that
\begin{align*}
    \frac{4}{d}\int_\rho^{\rho+d/4}\operatorname{Av}_e J_e(R)\,dR\le& \frac{8}{d\,|\mathbb S^{n-1}|}\iint_{B_t\times B_t}\frac{u(x)u(w)^q}{|x-w|^{n-1}}\,dw\,dx\\
    =&\frac{8}{d\,|\mathbb S^{n-1}|}\iint_{\R^n\times\R^n}\frac{U(x)U(w)^q}{|x-w|^{n-1}}\,dw\,dx.
\end{align*}
Averaging \eqref{F(R)_estimate} for $F(R)$ over $(\rho,\rho+d/4)$
and using $F(R)\ge F(\rho)$ gives \eqref{radius:pairs}.
\end{proof}

\subsection{Proof of the integral estimate}
We now prove Proposition~\ref{prop:integral}. To estimate $F(R)$, we split the double integral in \eqref{radius:pairs} into short and long distances.
\begin{proof}[Proof of Proposition~\ref{prop:integral}]
We first prove $F(1)\le C$, assuming $B_2\subset\Omega$. Fix $1\le\rho<t\le\frac{5}{4}$, put $d=t-\rho$ and $U=u\mathbf1_{B_t}$.
Choose $0\le\psi\le1$ smooth, equal to one on $B_{\rho+d/4}$, supported in $B_{\rho+d/2}$ and satisfying $|\nabla\psi|\le C/d$.

For each $h\in\R^n$, H\"older's inequality implies
\[
 \int_{\R^n}U(x)U(x+h)^q\,dx
 \le
 \left(\int_{\R^n}U(x)^{q+1}\,dx\right)^{1/(q+1)}
 \left(\int_{\R^n}U(x+h)^{q+1}\,dx\right)^{q/(q+1)}
 =F(t).
\]
Fix $b>0$. On $|x-y|<b$, a change of variable $h=y-x$ and above bound imply
\[
 \iint_{|x-y|<b}\frac{U(x)U(y)^q}{|x-y|^{n-1}}\,dx\,dy
 =\int_{|h|<b}\frac{1}{|h|^{n-1}}\left(\int_{\R^n}U(x)U(x+h)^q\,dx\right)dh
 \le|\mathbb S^{n-1}|\,bF(t).
\]
On $|x-y|\ge b$, we use $|x-y|^{1-n}\leq b^{1-n}$ then integrate over $\R^n\times\R^n$ to obtain
\[
 \iint_{|x-y|\ge b}\frac{U(x)U(y)^q}{|x-y|^{n-1}}\,dx\,dy
 \le b^{1-n}
      \left(\int_{B_t}u\,dx\right)
      \left(\int_{B_t}u^q\,dy\right)
 \le C b^{1-n}\int_{B_t}u,
\]
where the last inequality follows from \eqref{mass:growth} and
$t\le 5/4$. Combining the two estimates yields
\[
 \frac{C}{d}\iint_{\R^n\times\R^n}
       \frac{U(x)U(y)^q}{|x-y|^{n-1}}\,dx\,dy
 \le C\frac{b}{d}F(t)
    +C\frac{b^{1-n}}{d}\int_{B_t}u.
\]
With the choice $b=\dfrac{d\delta}{4C}$, the first term is then $\dfrac{\delta}{4}F(t)$, and $\dfrac{b^{1-n}}{d}=Cd^{-n}$. In \eqref{def:bound}, we choose a nonnegative cutoff $\psi\in C^\infty_c(B_{\rho+3d/4}),~\psi=1$ on $B_{\rho+d/4}$ and $|\nabla\psi|\leq\dfrac{A}{d}$ and $\varepsilon=\delta/4$ to derive
\[
 (1+\delta)F(\rho)\le\big(1+\frac{\delta}{2}\big)F(t)+C+C_\delta\int_{B_t}(d^{-sp}u^p+d^{-n}u)\,dx .
\]
Since $t\leq\dfrac{5}{4}$ and $d<1$, by Young's inequality, there exist constants $C<\infty$ and $k>n$ such that
\[C_\delta d^{-n}\int_{B_t}u\leq\frac{\delta}{8}F(t)+Cd^{-k},\quad C_\delta d^{-sp}\int_{B_t}u^p\le\frac{\delta}{8}F(t)+Cd^{-k}. \]
Dividing each side by $1+\delta$, by $d<1$, we obtain
\begin{equation}\label{radius:input}
 F(\rho)\le\sigma F(t)+C(t-\rho)^{-k},\qquad
 \sigma=\frac{1+3\delta/4}{1+\delta}<1.
\end{equation}

Choose $\theta\in(\sigma^{1/k},1)$ and put
\[S=\sup_{1\le\rho<5/4}(5/4-\rho)^k F(\rho).\]
Since $F(5/4)<\infty$, $S$ is finite. For $t=5/4-\theta(5/4-\rho)$, we have $5/4-t=\theta(5/4-\rho)$ and $t-\rho=(1-\theta)(5/4-\rho)$. Multiplying \eqref{radius:input} by $(5/4-\rho)^k$ and taking the supremum yields
\[ S\le\sigma\theta^{-k}S+C(1-\theta)^{-k}. \]
Since $\sigma\theta^{-k}<1$, we obtain $F(1)\le 4^kS\le C$.

Finally, apply $\int_{B_1}v^{q+1}\leq C$ to $v(y)=r^\beta u(x_0+ry)$ on $B_2$. Changing variables implies
\[
 r^{\beta(q+1)-n}\int_{B_r(x_0)}u^{q+1}\,dx=\int_{B_1}v^{q+1}\,dy\le C,
\]
which proves \eqref{eq:puremass}.
\end{proof}

\section{Proofs of the main theorems}\label{sec:local}
The integral estimates on expanding balls give Theorem~\ref{th:main} directly.

\begin{proof}[Proof of Theorem~\ref{th:main}]
Let $u$ be an entire weak solution and $q>p-1$. Proposition~\ref{prop:integral} states
\[  0\le \int_{B_R}u^{q+1}\le C R^{n-\beta(q+1)},\qquad  n-\beta(q+1)=\frac{(n-sp)(q+1)-np}{q-p+1}<0 .
\]
For $n>sp$, the strict inequality follows from $q+1<p_s^*$. If $n\le sp$, the numerator is at most $-np$. The integral is nondecreasing in $R$ and tends to zero, so $u=0$ almost everywhere.

For $0<q\le p-1$, apply Liu's nonexistence theorem for supersolutions \cite[Theorem~1.2(i)--(ii)]{Liu2025}. Its hypotheses hold because $q\le p-1<q_S$ when $sp<n$, and it covers every $q>0$ when $sp\ge n$. To match Liu's normalization, take $v(x)=u(2^{1/(sp)}x)$. Then $\frac12L_{s,p}v=v^q$ and hence $v=0$ almost everywhere.
\end{proof}

To obtain Theorem~\ref{th:local}, we use the same estimates on a fixed ball for rescaled functions. We first bound the value at the center of an interior ball. The local energy and the tail are estimated on the same scale.

\begin{proof}[Proof of Theorem~\ref{th:local}]
Let $B_{2r}(x_0)\subset\Omega$ and put $v(y)=r^\beta u(x_0+ry)$. Then $v$ solves the equation on $B_2$ by \eqref{eq:scaling}, and Proposition~\ref{prop:integral} states $\int_{B_1}v^{q+1}\le C$.

If $sp\le n$, write $L_{s,p}v=Vv^{p-1}$ with $V=v^{q-p+1}$. Then the subcritical condition $q<p_s^*-1$ implies $h=\dfrac{q+1}{q-p+1}>\dfrac{n}{sp}$. The coefficient $V$ satisfies
\[
 \int_{B_1}V^h=\int_{B_1}v^{q+1}\le C.
\]
Then Lemma~\ref{known:reg} on $B_1$ gives
\[
 v(0)\le C\inf_{B_{1/2}}v
 \le C\left(|B_{1/2}|^{-1}\int_{B_{1/2}}v^{q+1}\right)^{1/(q+1)}\le C .
\]
If $sp>n$, take $0\le\eta\le1$ smooth, equal to one on $B_{1/2}$ and supported in $B_{3/4}$. Then $[v]^p_{W^{s,p}(B_{1/2})}\leq E(\eta v)$. Lemma~\ref{lem:cut} on $B_1$, H\"older's inequality and $p<q+1$ bounds the full $W^{s,p}$ energy by
\[
 \|v\|_{W^{s,p}(B_{1/2})}^p\le C\left(\int_{B_1}v^p+E(\eta v)\right)
 \le C\int_{B_1}(v^p+v^{q+1})\le C.
\]
The fractional Morrey inequality \cite[Theorem~8.2]{Hitch} gives $v(0)\le C$ in this case as well. Hence $u(x_0)\le Cr^{-\beta}$. Taking $r=\operatorname{dist}(x_0,\partial\Omega)/2$ proves \eqref{local:point}.

To prove \eqref{local:ball}, we apply \eqref{local:point} to $v$ in $B_2$. Since $\operatorname{dist}(y,\partial B_2)\ge1/2$ on $B_{3/2}$, we have $\sup\limits_{B_{3/2}}v\le C$. Choose a smooth cutoff $\psi$ equal to one on $B_1$ and supported in $B_{5/4}$. By \eqref{def:bound} on $B_{3/2}$ and \eqref{mass:tail} at radius $1$,
\begin{align*}
 [v]_{W^{s,p}(B_1)}^p\le E(\psi v)\le C\int_{B_{3/2}}(v^p+v^{q+1})\le C,\quad
 \int_{|y|>1}\frac{v(y)^{p-1}}{|y|^{n+sp}}\,dy\le C(\inf_{B_1}v)^{p-1}\le C .
\end{align*}
Finally, $[v]_{W^{s,p}(B_1)}=r^{\beta+s-n/p}[u]_{W^{s,p}(B_r(x_0))}$. Changing variables in the tail integral gives
\[
 \int_{|y|>1}\frac{v(y)^{p-1}}{|y|^{n+sp}}\,dy
 =r^{\beta(p-1)+sp}\int_{|x-x_0|>r}\frac{u(x)^{p-1}}{|x-x_0|^{n+sp}}\,dx .
\]
These two identities and the supremum bound give \eqref{local:ball}.
\end{proof}

\medskip
{\textbf{AI disclosure statement.}}
This work originated from our study of OpenAI's proof of the subcritical H\'enon--Lane–-Emden conjecture, which relies on an explicit Newtonian potential representation of the solutions. Our objective was to understand how this method might be adapted to equations for which such a representation is unavailable. Using the fractional $p$-Laplacian as a model case, we engaged in a series of exchanges with ChatGPT (OpenAI) to develop a proof based directly on the weak formulation and to organize its presentation. All mathematical results and proofs were reviewed and verified by the authors, who take full responsibility for the content of the manuscript.

\medskip
{\textbf{Acknowledgments.}} 
The authors are partially supported by the National Natural Science Foundation of China (Grant No. W2531006, 12250710674 and 12031012) and the Institute of Modern Analysis-A Frontier Research Center of Shanghai. 
\medskip

{\textbf{Data availability statement.}} Data will be made available on reasonable request.
\medskip

{\textbf{Conflict of interest statement.}} There is no conflict of interest.

\end{document}